\documentclass[11pt]{amsart}%
\usepackage{amscd,amsmath,latexsym,amsthm,amsfonts,amssymb,graphicx,color,geometry,hyperref}
\usepackage{url}

\usepackage{placeins}
\usepackage[utf8]{inputenc}
\usepackage{amsmath}
\usepackage{enumitem}
\usepackage{dsfont}
\usepackage[scr=rsfs]{mathalpha}
\usepackage{hyperref}
\usepackage{pifont}
\usepackage{xcolor}
\usepackage{biblatex}
\usepackage{amsfonts}
\usepackage{bm} 
\usepackage{amssymb}
\usepackage{graphicx}
\usepackage[all]{xy}
\usepackage{indentfirst}
\usepackage{graphicx}
\usepackage{graphics}
\usepackage{pict2e}
\usepackage{epic}
\numberwithin{equation}{section}
\usepackage{dsfont}
\providecommand{\U}[1]{\protect\rule{.1in}{.1in}}
\theoremstyle{plain}
\newtheorem{thm}{Theorem}[section]
\newtheorem{lem}[thm]{Lemma}
\newtheorem{cor}[thm]{Corollary}

\newtheorem{prop}[thm]{Proposition}

\newtheorem{teo}{Theorem}
\newtheorem*{tem}{Theorem}

\theoremstyle{definition}

\newtheorem{?}[thm]{Problem}
\newtheorem{exa}[thm]{Example}
\theoremstyle{definition}

\begin{document}
\title[]{Cyclic and Hilbert-Schmidt weighted composition operators on Paley-Wiener spaces}

\author{Ben-Hur Eidt, Juan Manzur, Charles F. Santos
and
Osmar R. Severiano* 
}

\address[B. H. Eidt]{CFM, Universidade Federal de Santa Catarina, Florianópolis, 88040-900}  
\email{benhur96dt@gmail.com.}

\address[J. Manzur]{Departamento de Matemáticas, Universidad del Atlántico, Puerto Colombia, Colombia}  
\email{jcmanzur@mail.uniatlantico.edu.co}

\address[C. F. Santos]{ICEx, Universidade Federal de Minas Gerais, Belo Horizonte, Brazil, 31270-901.}
\email{charlesfsantos@mat.ufmg.br}

\address[O. R. Severiano]{ICEx, Universidade Federal de Minas Gerais, Belo Horizonte, Brazil, 31270-901.}
\email{osmarseveriano@ufmg.br}
\thanks{* Corresponding author.}


	
\begin{abstract} In this paper, we study bounded weighted composition operators on the full range of Paley-Wiener spaces $B^2_\sigma$ for $\sigma>0.$ We  completely characterize which of these operators are Hilbert-Schmidt and determine their Hilbert–Schmidt norms. We also provide a complete characterization of cyclic bounded weighted composition operators and show that none of them are supercyclic. As a consequence, we characterize the bounded weighted composition operators that are complex symmetric, normal, self-adjoint or unitary. The zeros of the weight function play a key role in our analysis.
\end{abstract}
	
\maketitle

\section{Introduction}

Let $H$ be a complex topological vector space of complex-valued analytic functions on a subset $\Omega\subset \mathbb{C}.$ Given functions $\psi:\Omega\to \mathbb{C}$ and $\phi:\Omega\to \Omega,$ the weighted composition operator $W_{\psi, \phi}$ on $H$ as symbol $\phi$ and weight $\psi$ is the linear operator defined by 
\begin{align*}
(W_{\psi,\phi}f)(z)=\psi(z)f(\phi(z)),\quad f\in H.
\end{align*}
When $\psi\equiv1$ (resp. $\phi(z)=z$), the corresponding operator, denoted by $C_{\phi}$ (resp. $M_{\psi}$), is known as a composition operator with symbol $\phi$ (resp. a multiplication operator
with weight $\psi$).
Operators of this type have been studied on a variety of analytic function spaces  and has become an active research topic within linear dynamics \cite{Bourdon-Shapiro,Le,Matache, Shapiro-Smith,Yousefi-Rezaei}.

The interplay between the analytic properties of functions and the operator-theoretic properties of the transformations they induce is a central theme in the study of operators on spaces of analytic functions. Weighted composition operators provide a concrete setting in which to investigate this interplay, as their behaviour depends on both the composition symbol and the weight function. A fundamental problem in this context is to determine the extent to which the presence of a weight changes the structural and dynamical properties of a composition operator.

In this paper, we address this problem in the setting of the Paley–Wiener spaces $B^2_\sigma,$ for $\sigma>0.$ In \cite{Chacon}, Chacón, Chacón, and Giménez initiated the study of composition operators on the classical Paley-Wiener Hilbert space $B^2_\pi.$  They proved that $C_\phi$ is bounded on $B_\pi^2$ if and only if
\begin{align*}
\phi(z)=az+b\ \text{where} \ a\in \mathbb{R} \ \text{with} \ 0<|a|\leq 1 \ \text{and} \ b\in \mathbb{C}.
\end{align*}
They also showed that no bounded composition operator on this space is compact or supercyclic. The same boundedness criterion holds on $B_\sigma^2,$ for every $\sigma>0$. Subsequently, Hai, Noor and Severiano \cite{Hai} characterized the cyclic bounded composition operators on each Paley–Wiener space $B^2_\sigma$ and established the absence of supercyclicity. They also completely characterized which these operators are complex symmetric, normal, self-adjoint and unitary.

Recently, Hai, Huy and Tien \cite{Hay-Huy-Tien} studied weighted composition operators acting between different Paley-Wiener spaces $W_{\psi, \phi}:B^p_\sigma\to B^q_\tau,$ where $0<p,q\leq \infty$ and $\sigma, \tau>0.$ In particular, they established the following boundedness criterion. 
\begin{tem}Let $\sigma, \tau>0,$ $0<p\leq q\leq\infty$ and let $\psi,\phi$ be entire functions with $\psi\not\equiv 0.$ Then  $W_{\psi, \phi}:B^p_\sigma\to B^q_\tau$ is bounded if and only if one of the following conditions holds
\begin{enumerate}[label=\textnormal{(\arabic*)}]
\item $\phi$ is constant and $\psi\in B^q_\tau.$
\item $\phi(z)=az+b,a\in \mathbb{R}, 0<\sigma|a|\leq \tau, b\in \mathbb{C}$ and $\psi\in B^{\infty}_{\tau-\sigma|a|}.$
\end{enumerate}
\end{tem}
Results regarding which of these operators are compact were also obtained. If $\sigma=\tau,$ this criterion reveals a natural distinction between two classes of bounded weighted composition operators on $B^2_\sigma$ with non-constant symbols. Indeed, when $|a|=1$, the boundedness forces the weight to be constant. When $0<|a|<1$, the criterion allows a much larger class of weights. In particular, suitable choices of the weight give rise to compact operators, a phenomenon that is absent in the composition operators on $B^2_\sigma$. It is therefore natural to ask whether this additional freedom also gives rise to new examples of cyclic or complex symmetric operators.

One of the main results of this paper is that cyclicity imposes a strong rigidity condition on the weight. More precisely:

\begin{thm}\label{thm-cyclic} Let $\psi,\phi$ be entire functions with $\psi \not\equiv 0$ and such that $W_{\psi, \phi}:B^2_\sigma\to B^2_\sigma$ is bounded. Then $W_{\psi, \phi}$ is cyclic if and only if $C_{\phi}$ is cyclic and $\psi$ is a constant function.
\end{thm}

 We further show that no bounded weighted composition operator on $B_\sigma^2$ is supercyclic. 
The zero set of the weight plays a role in our proof of Theorem \ref{thm-cyclic}. The methods developed in the study of cyclicity also yield a rigidity result for complex symmetry, as follows.

\begin{thm} Let $\psi, \phi$ be entire functions with $\psi \not\equiv 0$ and such that $W_{\psi, \phi}:B^2_\sigma\to B^2_\sigma$ is bounded. Then $W_{\psi, \phi}$ is complex symmetric if and only if one of the following conditions holds 
\begin{enumerate}[label=(\arabic*), font=\normalfont]
\item  $\phi$ is a constant function and $\psi\in B^2_\sigma.$
\item  $C_{\phi}$ is complex symmetric on $B^2_\sigma$ and $\psi$ is a constant function. 
\end{enumerate}
\end{thm}
As a consequence, we obtain a complete characterization of normal, self-adjoint and unitary weighted composition operators on $B^2_\sigma$. Another main result that we show concerns the Hilbert–Schmidt property.

\begin{thm} Let $\psi, \phi$ be entire functions with $\psi \not\equiv 0$ and such that $W_{\psi, \phi}:B^2_\sigma\to B^2_\sigma$ is bounded.  Then $W_{\psi, \phi}$ is Hilbert-Schmidt if and only if one of the following conditions holds 
\begin{enumerate}[label=(\arabic*), font=\normalfont]
\item $\phi$ is constant function and $\psi\in B^2_\sigma.$
\item $\phi(z)=az+b,$ $a\in \mathbb{R},$ $0<|a|<1,$ $b\in \mathbb{C}$ and $\psi\in L^2(\mathbb{R}).$
\end{enumerate}
\end{thm}

 This paper is organized as follows. In Section \ref{s1}, we collect some definitions, notations and results that are used in our work. In particular, based on the boundedness criterion of weighted composition operators established in \cite{Hay-Huy-Tien}, we introduce the terminology of operators $W_{\psi, \phi}$ of type I and II.  In Section \ref{s4}, we study the zeros of the weight function $\psi\in B^{\infty}_\delta$ and then we characterize the cyclic bounded weighted composition operators on $B^2_\sigma$ (see Corollary \ref{cyclic-operator}). In Section \ref{s5}, as a consequence of the result obtained in Section 4 on cyclicity,  we completely characterize the bounded weighted composition operators on $B^2_\sigma$ that are complex symmetric, normal, self-adjoint and unitary (see Theorem \ref{complex symmetry}). In Section \ref{s3}, we completely characterize the bounded weighted composition operators on $B^2_\sigma$ that are Hilbert-Schmidt and determine their Hilbert-Schmidt norms
(see Theorem \ref{Hilbert-Schmidtness}).

Some of our main results are summarized in the following table.  In the last two columns, $\psi\equiv c.$

\begin{center}
Table: Properties of weighted composition operators on $B^2_\sigma.$
\end{center}
\[
\begin{array}{l|ccccc}\hline
 \phi(z)=az+b, a\in\mathbb{R},b\in \mathbb{C}& a=0 &0<|a|<1&a=-1&a=1 \\ \hline
 
\text{Cyclic} \ W_{\psi, \phi}&\text{never}& \text{never}& \text{never}&\substack{c\in \mathbb{C},\ b\in \mathbb{C}\backslash \mathbb{R} \ \text{or} \\ \ 0<|b|\leq \pi/\sigma \ \text{for} \ b\in \mathbb{R}}\\

\text{Comp. Symmetric} \ W_{\psi, \phi}& \text{always}&\text{never}&\text{always}& \text{always}\\

\text{Normal} \ W_{\psi,\phi}&\psi\in \mathbb{C}k_b& \text{never}&c\in \mathbb{C}, b\in \mathbb{R}&c\in \mathbb{C}\\

\text{Self-adjoint}\ W_{\psi, \phi}& \psi\in \mathbb{R}k_b& \text{never}& c, b\in \mathbb{R}&c\in \mathbb{R}, b\in i\mathbb{R} \\

\text{Unitary} \ W_{\psi, \phi}& \text{never}&\text{never}& |c|=1, b\in \mathbb{R}& |c|=1, b\in \mathbb{R}\\

\text{Hilbert-Schmidt} \ W_{\psi,\phi}& \text{always}& \psi\in L^2(\mathbb{R})& \text{never}&\text{never} \\\hline
\end{array}
\]

\section{Preliminaries}\label{s1}
As usual, $\mathbb{N}=\{1,2,\ldots\}$ and $\mathbb{N}_0=\mathbb{N}\cup\{0\}.$ We write $\mathrm{Im}(z)$ and $\mathrm{Re}(z)$ to denote the imaginary and real parts of the complex number $z,$ respectively. If $f:X\to X$ is a function and $n\in \mathbb{N},$ then the $n$-th iterate of $f$ is 
 $f^{n}=f\circ f \circ\cdots\circ f$ ($n$ times). For convenience, we write $f^{0}$ to be the identity function. Given $Y\subset X,$ we denote by $f_{|Y}$ the restriction of $f$ to the subset  $Y.$ The orbit of $z\in X$ for $f$ is the set $\mathrm{orb}(f,z)=\{z, f(z), f^2(z), f^3(z), \ldots\}.$

Throughout the paper, $H$ always denotes a complex Hilbert space. The \textit{unit sphere} of $H$ is given by $S_{H}=\{x\in H:\|x\|=1\}.$ The \textit{orthogonal complement} of $M\subset H$ is $M^{\perp}=\{x\in H:\langle x,y\rangle=0, \ \text{for all} \ y\in M\}.$ Given the Hilbert spaces $H_1$ and $H_2,$ we denote by $L(H_1,H_2)$ the set of all continuous linear maps $T:H_1\to H_2$ and we call each member of $L(H_1,H_2)$ an \textit{operator}. For simplicity, we write $L(H)$ instead of $L(H,H).$ If $T\in L(H)$ then: the norm of $T$ is $\|T\|=\sup\{\|Tx\|: x\in S_H\},$ the kernel of $T$ is $\mathcal{N}(T)=\{x\in H: Tx=\textbf{0}\}$ and the range of $T$ is $\mathcal{R}(T)=\{Tx:x\in H\}.$ Let $T^*$ be the adjoint of $T\in L(H),$ it is well know that $\mathcal{N}(T^*)=(\mathcal{R}(T))^{\perp}.$ We say that $T\in L(H)$ is \textit{supercyclic} if there exists $x\in H$ such $\mathbb{C}\cdot\mathrm{orb}(T,x):=\{\lambda T^nx:\lambda \in \mathbb{C}, n\in \mathbb{N}_0\}$ is dense in $H.$ If the span of $\mathrm{orb}(T,x)$ is dense in $H,$ then $T$ is said to be \textit{cyclic}. In these cases $x$ is called a \textit{supercyclic} and \textit{cyclic} vector for $T,$ respectively. It is clear that the class of cyclic operators includes supercyclic operators.  A \textit{conjugation} on $H$ is a map $J:H\to H$ satisfying $J^2=I$ (where $I$ denotes the identity operator) and $\langle Jx,Jy\rangle=\langle y,x\rangle$ for all $x,y\in H.$ We say that $T\in L(H)$ is \textit{complex symmetric} if $T=JT^*J$ for some conjugation $J$ on $H.$ The class of complex symmetric operators on a separable Hilbert space includes the normal operators \cite{Garcia-Putinar}. Two Hilbert spaces $H_1$ and $H_2$ are isomorphic, and we write $H_1\simeq H_2,$ if there exists some invertible operator $T:H_1\to H_2.$ We say that   $T_1\in L(H_1)$ and $T_2\in L(H_2)$ are (isometrically) \textit{similar} if there exists an  (isometric) invertible operator $U:H_1\to H_2$ such that $T_1=U^{-1}T_2U.$ An operator $T\in L(H_1,H_2)$ is \textit{Hilbert-Schmidt} if there is an orthonormal basis  $(e_i)_{i\in I}$ of $H_1$ for which  \begin{align*}\|T\|_{HS}:=\left(\sum_{i\in I}\|Te_i\|_{H_2}^2\right)^{1/2}<\infty.
\end{align*}

 Now we introduce the main framework of our study: \textit{weighted composition operator on Paley-Wiener spaces}. First, recall that a entire function $f$ is said to be of \textit{exponential type} if the inequality $|f(z)|\leq Be^{A|z|}$ holds for all $z\in \mathbb{C}$ and for some constants  $A,B>0.$ The \textit{exponential type} $\sigma$ of $f$ is defined as the infimum of all $A$ for which this inequality  holds and for $f\not\equiv 0$ it is determined by
\begin{align}
\sigma=\limsup_{r\to \infty} \frac{\operatorname{log} M_f(r)}{r} \quad \text{where} \quad M_f(r)=\max_{|z|=r}|f(z)|.
\end{align}

For $\sigma>0,$ the \textit{Paley-Wiener space} $B_\sigma^2$  consists of all entire functions  of exponential type $\leq\sigma$  whose restriction to $\mathbb{R}$ belongs to $L^2(\mathbb{R}).$  Each space $B^2_\sigma$ is a Hilbert space when endowed with the inner product
\begin{align*}
\langle f, g\rangle=\int^{\infty}_{-\infty}f(t)\overline{g(t)}dt.
\end{align*}
We use $\|\cdot\|_\sigma$ to denote the corresponding norm. This norm makes $B^2_\sigma$ a reproducing kernel Hilbert space. This means that for each $w\in \mathbb{C}$ there exists a function $k_w\in B^2_\sigma,$ called \textit{reproducing kernel} for $B^2_\sigma$ at $w,$ satisfying $f(w)=\langle f, k_w\rangle$ for all $f\in B^2_\sigma.$ It is well known (see \cite[Theorem 16]{Branges})  that the function $k_w$ on $B^2_\sigma$ is given by  
\begin{align*}
k_w(z)=\begin{cases}
\frac{\sin \sigma(z-\overline{w})}{\pi(z-\overline{w})},& \text{if}\ z\neq \overline{w},\\
\sigma/\pi, & \text{if} \ z=\overline{w},
\end{cases}
\end{align*}
and therefore its norm is 
\begin{align}\label{norm of kernel}
\|k_w\|_\sigma^2=
\begin{cases}
\frac{\sinh 2\sigma \mathrm{Im}(w)}{2\pi \mathrm{Im}(w)},& \text{if} \ w\in  \mathbb{C}\backslash\mathbb{R},\\
\sigma/\pi, & \text{if} \ w\in \mathbb{R}.
\end{cases}
\end{align}
The sequence $(k_{\frac{\pi n}{\sigma}})_{n=-\infty}^{\infty}$  constitutes an orthogonal basis for $B^2_{\sigma}$ and therefore by Parseval’s identity
\begin{align*}
\|f\|^2_{\sigma}=\sum_{n=-\infty}^{\infty}|\langle f, \textbf{K}_n\rangle|^2, \quad f\in B^2_\sigma.
\end{align*}
where $\textbf{K}_n$ is the normalized reproducing kernel of $k_{\frac{\pi n}{\sigma}}.$

According to the Paley-Wiener Theorem, every $f\in B^2_\sigma$ can be represented as the \textit{inverse} Fourier transform $\mathfrak{F}$; that is,
\[
f(z)=(\mathfrak{F}^{-1}F)(z):=\frac{1}{\sqrt{2\pi}}\int_{-\sigma}^\sigma F(t)e^{izt}dt
\]
for some $F\in L^2[-\sigma,\sigma],$ where $L^2[-\sigma,\sigma]$ denotes the closed subspace of $L^2(\mathbb{R})$ consisting of those functions which vanish a.e. outside of $[-\sigma, \sigma].$ This shows us that $B^2_{\sigma}=\mathfrak{F}^{-1}(L^2[-\sigma, \sigma]).$ Moreover, by Parseval’s identity, we have that $\mathfrak{F}:B^2_\sigma\to L^2[-\sigma,\sigma]$ is an isometric isomorphism. We refer the reader to the references \cite{Boas, Branges, Levin} for more details on these spaces.

The following lemma shows how the adjoints of bounded weighted composition operators on $B^2_\sigma$ act on reproducing kernels.

\begin{lem}\label{reproducing} If $W_{\psi, \phi}L(B^2_{\sigma})$ and $w\in \mathbb{C},$ then $W_{\psi, \phi}^*k_w=\overline{\psi(w)}k_{\phi(w)}.$
\end{lem}

\begin{proof} Since for every $f\in B^2_{\sigma},$ we have
\begin{align*}
\langle f,W_{\psi,\phi}^*k_w\rangle=\langle W_{\psi,\phi}f,k_w\rangle=\psi(w)f(\phi(w))=\psi(w)\langle f, k_{\phi(w)}\rangle=\langle f, \overline{\psi(w)}k_{\phi(w)}\rangle, 
\end{align*}
it follows that  $W_{\psi, \phi}^*k_w=\overline{\psi(w)}k_{\phi(w)}.$
\end{proof}

As we are interested in the behavior of the orbits of weighted composition operators, let us also compute the $n$-th iterate of such operators.  For every $n\in \mathbb{N},$ we have
\begin{align*}
(W_{\psi,\phi}^nf)(z)=\prod_{j=0}^{n-1}\psi(\phi^j(z))f(\phi^n(z)).
\end{align*}

Now we introduce a set that will be fundamental to our work. For $\delta\geq0,$ the set $B^{\infty}_{\delta}$ consists of all entire functions of exponential type $\leq \delta$ whose restriction to $\mathbb{R}$ are bounded. The next result, observed in \cite[page 23]{Hay-Huy-Tien}, identifies $ B^{\infty}_0$ and will be used frequently.

\begin{lem} \normalfont \label{constant} $B^{\infty}_0$  consists only of constant functions.
\end{lem}

According to \cite[Proposition 3.1, Theorem 3.5]{Hay-Huy-Tien} the only bounded weighted composition operators on $B^2_{\sigma}$ are as follows.

\begin{teo}[Boundedness]\label{boundedness} \normalfont Let $\psi, \phi$ be entire functions with $\psi\not\equiv0$. Then $W_{\psi,\phi}\in L(B^2_\sigma)$ if and only if one of the following conditions holds
\begin{enumerate}[label=\textnormal{(\arabic*)}]

\item $\phi$ is constant and $\psi\in B^2_{\sigma}.$

\item $\phi(z)=az+b,a\in \mathbb{R},0<|a|\leq1,b\in \mathbb{C}$ and $\psi\in B^{\infty}_{(1-|a|)\sigma}.$
\end{enumerate}
\end{teo}

Note that if $\psi\equiv0$ then $W_{\psi, \phi}$ is the null operator. For this reason, from here on, we consider entire functions $\psi, \phi$ with $\psi\not\equiv 0.$ In this case, we say that $W_{\psi,\phi} \in L(B^2_\sigma)$ is of \textit{type} I if $\psi$ and $\phi$ are as in (1) of Theorem \ref{boundedness} and of \textit{type} II if $\psi$ and $\phi$ are as in (2) of Theorem \ref{boundedness}. In particular, Lemma \ref{constant} implies that if $W_{\psi,\phi}$ is of type II and $|a|=1$ then $\psi$ is constant and therefore $W_{\psi, \phi}$ is a scalar multiple of $C_{\phi}.$ Moreover, notice that each $W_{\psi, \phi}$ of type I has rank one. Indeed, if $\phi\equiv b$ then for every $f\in B^2_\sigma$ we have $W_{\psi,\phi}f=\langle f,k_b\rangle \psi.$

\begin{exa}\label{exa1} For $a\in \mathbb{R}$ with $0<|a|<1$ and $b\in \mathbb{C},$ consider the entire functions
$\phi(z)=az+b,$ $ \psi_1(z)=e^{i(1-|a|)\sigma z}$ and $\psi_2(z)=\frac{\sin(1-|a|)\sigma z}{(1-|a|)\sigma z},$ where $\psi_2(0)=1.$
Since $\psi_1$ and $\psi_2$ have exponential type $\leq (1-|a|)\sigma$ and are bounded on $\mathbb{R},$ it follows from \cite[Theorem 3.5]{Hay-Huy-Tien} that $W_{\psi_1,\phi}$ and $W_{\psi_2, \phi}$ are bounded on $B^2_\sigma.$ 
\end{exa}
\section{Cyclicity of \texorpdfstring{$W_{\psi,\phi}$}{} } \label{s4}

We begin this section by recalling that, by Hadamard’s factorization theorem, an entire
function $f$ of exponential type with finitely many zeros can be written in the form
\begin{align*}
f(z)=e^{p(z)}q(z),
\end{align*}
where $q$ is a polynomial whose roots are the zeros of $f,$ counted with multiplicity, and $p(z)=\alpha z+\beta$ with $\alpha,\beta\in \mathbb{C}.$ This allows us to establish the following dichotomy.

\begin{lem}\label{zeros} Let $\psi$ be an entire function with $\psi\not\equiv0.$ If $\psi\in B^{\infty}_{\delta}$ then one of the following conditions occurs 
\begin{enumerate}[label=\textnormal{(\arabic*)}]
\item $\psi$  has infinitely many distinct zeros.
\item There exist $c\in \mathbb{C}\backslash\{0\}$ and $d\in \mathbb{R}$ such that $\psi(z)=ce^{idz}. $
\end{enumerate}
\end{lem}

\begin{proof} It is enough to consider $\psi$ with a finite number of zeros. In this case, we have $
\psi(z)=e^{p(z)}q(z),$
where $q$ is a polynomial whose roots are the zeros of $\psi$ and $p(z)=\alpha z+\beta$ with $\alpha,\beta\in \mathbb{C}.$ \\
\textbf{Claim :} The degree of $q$ is zero and $\mathrm{Re}(\alpha)=0.$\\
Indeed, assume that the degree of $q$ is greater than zero or $\mathrm{Re}(\alpha)\neq0$ to reach a contradiction. If 
\begin{align*}
q(z)=a_0\prod_{j=1}^n(z-a_j)
\end{align*}
where $a_0,a_1,\ldots,a_n\in \mathbb{C}$ with $a_0\neq0,$ then
\begin{align}\label{log}
 \log \|\psi_{|\mathbb{R}}\|_{\infty}\geq\log |e^{p(z)}q(z)|=\mathrm{Re}(\alpha z)+\mathrm{Re}(\beta)+\log |a_0|+\sum_{j=1}^n\log |z-a_j|
\end{align}
for every $z\in \mathbb{R}.$ Now we define 
\begin{align*}
\tilde{\alpha}=
\begin{cases}
1, & \text{if} \ \mathrm{Re}(\alpha)=0,\\
\frac{\mathrm{Re}(\alpha)}{|\mathrm{Re}(\alpha)|}, & \text{if} \ \mathrm{Re}(\alpha)\neq0.
\end{cases}
\end{align*}
For $t>0,$ we choose $z=\tilde{\alpha}t$ and then by \eqref{log}, we obtain
\begin{align*}
\log \|\psi_{|\mathbb{R}}\|_{\infty}&\geq t|\mathrm{Re}(\alpha)|+\mathrm{Re}(\beta)+\log |a_0|+\sum_{j=1}^n\log |t-\tilde{\alpha}a_j|\to \infty,
\end{align*}
as $t\to \infty,$ whenever the degree of $q$ is greater than zero or $\mathrm{Re}(\alpha) \neq 0.$ However, this contradicts the fact that  $\psi_{|\mathbb{R}}$ is bounded.  Therefore, the degree of $q$ is zero and $\mathrm{Re}(\alpha)=0,$ which gives $\psi(z)=a_0e^{\beta}e^{i\mathrm{Im}(\alpha)z}.$ 
\end{proof}

\begin{prop}\label{similarity} Let $\phi(z)=az+b,a\in \mathbb{R},0<|a|\leq 1$, $b\in \mathbb{C}$ and $\psi(z)=e^{idz}$ where $d\in \mathbb{R}$ with $|d|\leq (1-|a|)\sigma.$ Then $W_{\psi,\phi}:B^2_{\sigma}\to B^2_\sigma$ is isometrically similar to the weighted composition operator $\widehat{W}_{\psi,\phi}:L^2[-\sigma,\sigma]\to L^2[-\sigma, \sigma]$ defined by
\begin{align*}
(\widehat{W}_{\psi,\phi}F)(t)=\frac{1}{|a|}e^{ib(t-d)/a}F\left( \frac{t-d}{a}  \right)\chi_{(d-|a|\sigma,d+|a|\sigma)}(t), \quad F\in L^2[-\sigma,\sigma],
\end{align*}
where $\chi_{(p,q)}$ denotes the characteristic function of the interval $(p,q).$ More precisely, 
\[
\xymatrix{
B^2_{\sigma} \ar[r]^{W_{\psi,\phi}} \ar[d]_{\mathfrak{F}} & B^2_{\sigma}\ar[d]^{\mathfrak{F}} \\
L^2[-\sigma, \sigma] \ar[r]^{\widehat{W}_{\psi,\phi}}  & L^2[-\sigma, \sigma] 
}
\]
is a commutative diagram. 
\end{prop}

\begin{proof} For the sake of simplicity, we assume $0<a<1.$  In this case, for every $f\in B^2_{\sigma},$ we use the change of variable $s=(t-d)/a$ and obtain
\begin{align*}
(\mathfrak{F}^{-1}\widehat{W}_{\psi,\phi}\mathfrak{F}f)(z)&=\frac{1}{\sqrt{2\pi}}\int^\sigma_{-\sigma}(\widehat{W}_{\psi,\phi}\mathfrak{F}f)(t)e^{izt}dt\\
&=\frac{1}{\sqrt{2\pi}}\int^\sigma_{-\sigma}\frac{1}{a}e^{ib(t-d)/a}(\mathfrak{F}f)\left( \frac{t-d}{a}  \right)\chi_{(d-a\sigma,d+a\sigma)}(t)e^{izt}dt\\
&=\frac{1}{\sqrt{2\pi}}\int^{d+a\sigma}_{d-a\sigma}\frac{1}{a}e^{ib(t-d)/a}(\mathfrak{F}f)\left( \frac{t-d}{a}  \right)e^{izt}dt\\
&=\frac{1}{\sqrt{2\pi}}\int^{\sigma}_{-\sigma}e^{ibs}(\mathfrak{F}f)\left(s  \right)e^{iz(as+d)}ds\\
&=e^{idz}\frac{1}{\sqrt{2\pi}}\int^{\sigma}_{-\sigma}(\mathfrak{F}f)\left(s  \right)e^{i(az+b)s}ds\\
&=e^{idz}\mathfrak{F}^{-1}(\mathfrak{F}f)(az+b)\\
&=e^{idz}f(az+b)\\
&=(W_{\psi,\phi}f)(z),
\end{align*}
which shows us that $\mathfrak{F}^{-1}\widehat{W}_{\psi,\phi}\mathfrak{F}=W_{\psi,\phi}.$ The proof for $-1<a<0$ is similar. This completes the proof. 
\end{proof}

In \cite[Proposition 2.7]{Bourdon-Shapiro}, Bourdon and Shapiro proved that if  the adjoint of $T\in L(H)$  has a multiple eigenvalue, then $T$ is not cyclic. This is one of the key ingredients that will be used to classify the bounded weighted composition operators on $B^2_\sigma$ that are cyclic.

With these results in hand, we are ready to prove the following.

\begin{thm}\label{cyclic} Let $\psi$ be an entire function with $\psi\not \equiv0.$ If $\phi(z)=az+b, a\in \mathbb{R},0<|a|<1,$ $b\in \mathbb{C}$ and $\psi \in B^{\infty}_{(1-|a|)\sigma},$ then 
\begin{enumerate}[label=\textnormal{(\arabic*)}]
\item $W_{\psi, \phi}^*$ is cyclic on $B^2_{\sigma}.$
\item \label{2} $W_{\psi, \phi}$ is not cyclic on $B^2_{\sigma}.$
\end{enumerate}
\end{thm}
\begin{proof} Let $\mathcal{Z}(\psi)$ denote the set of zeros of $\psi$ and $\alpha:=b/(1-a).$
Since $\mathcal{Z}(\psi)$ is countable, it follows that $\cup_{j=0}^{\infty}(\phi^j)^{-1}(\mathcal{Z}(\psi))$ is also countable. Now our goal is to prove that each $k_{\omega},$ for  $\omega\notin \{\alpha\}\cup_{j=0}^{\infty}(\phi^j)^{-1}(\mathcal{Z}(\psi)),$ is a cyclic vector for $W_{\psi, \phi}^*.$ Suppose that $f\in B^2_{\sigma}$ is orthogonal to the span of $\mathrm{orb}(W_{\psi,\phi}^*,k_\omega),$ then
\begin{align*}
 0=\langle f,(W_{\psi,\phi}^*)^nk_{\omega}\rangle =\langle W_{\psi, \phi}^nf,k_{\omega}\rangle  =(W_{\psi,\phi}^nf)(\omega)=\prod_{j=0}^{n-1}\psi(\phi^j(\omega))f(\phi^n(\omega)).
\end{align*}
Since $\psi(\phi^j(\omega))\neq 0$ for all $j\in \mathbb{N}_0,$ it follows that $f(\phi^n(\omega))=0$ for all $n\in \mathbb{N}_0.$ Moreover, $\omega\neq \alpha$ implies that $(\phi^n(\omega))_{n=0}^{\infty}$ is a sequence of distinct points with limit $\alpha\in \mathbb{C}.$ Therefore, $f\equiv0$ and $k_{\omega}$ is a cyclic vector for $W_{\psi, \phi}^*.$ This proves (1).
 According to Lemma \ref{zeros}, we must consider two cases.\\
\textbf{Case 1:} $\psi$ has an infinite number of zeros. Let $(z_n)_{n=0}^{\infty}$ be a sequence of distinct zeros of $\psi.$ Then by Lemma \ref{reproducing}, we have
\begin{align*}
W_{\psi,\phi}^*k_{z_n}=\overline{\psi(z_n)}k_{\phi(z_n)}=\textbf{0}.
\end{align*}
which shows that $0$ is an eigenvalue of infinite multiplicity for $\widehat{W}_{\psi,\phi}^*$. Therefore $W_{\psi,\phi}$ is not cyclic.\\
\textbf{Case 2:} $\psi(z)=ce^{idz}$ with $\mathbb{C}\backslash\{0\}$ and $d\in \mathbb{R}.$ Without loss of generality, we can assume $c=1$. By Proposition \ref{similarity}, $W_{\psi, \phi}$ is similar to the operator $\widehat{W}_{\psi,\phi}.$ Then it is enough to prove that $\widehat{W}_{\psi, \phi}$ is not cyclic. Since $\psi \in B^{\infty}_{(1-|a|)\sigma},$ we have $|d|\leq (1-|a|)\sigma.$ For simplicity, for every $d\in \mathbb{R}$ with $|d|\leq (1-|a|)\sigma,$ we put $I_d:=[-|a|\sigma+d, |a|\sigma+d]$ and $J_d:=[-\sigma,\sigma]\backslash I_d.$ Notice that $J_d$ has positive measure. Indeed, for $|d|<(1-|a|)\sigma$ the  result is immediate. For $|d|=(1-|a|)\sigma,$ we have  $d=\pm (1-|a|)\sigma.$ If $d=(1-|a|)$ we obtain $J_d=[-\sigma, (-2|a|+1)\sigma),$ while if $d=-(1-|a|)\sigma$ we obtain $J_d=((2|a|-1)\sigma,\sigma].$

In order, note that every function in $\mathcal{R}(\widehat{W}_{\psi, \phi})$ vanishes a.e. in $J_d$. Identifying $L^2(I_d)$ and $L^2(J_d)$ with subspaces of $L^2[-\sigma,\sigma]$ by extension by zero, we obtain
\[
L^2(J_d)=L^2(I_d)^\perp\subset \mathcal{R}(\widehat{W}_{\psi, \phi})^\perp=\mathcal{N}(\widehat{W}_{\psi, \phi}^*).
\]
Since $L^2(J_d)$ is infinite-dimensional, 0 is an eigenvalue of infinite multiplicity for $\widehat{W}_{\psi, \phi}^*$. Therefore $\widehat{W}_{\psi, \phi}$ is not cyclic. This proves (2).
\end{proof}

In \cite[Theorem 4]{Hai}, Hai, Noor and Severiano  established the following characterization for cyclicity of bounded composition operators on Paley-Wiener spaces.

\begin{teo}\label{result}\normalfont Let $\phi(z)=az+b$ where $a\in \mathbb{R}$ with $0<|a|\leq 1$ and $b\in \mathbb{C}.$ Then $C_{\phi}$ is cyclic on $B^2_{\sigma}$ if and only if $a=1$ and either $b\in \mathbb{C}\backslash\mathbb{R}$ or $0<|b|\leq \pi/\sigma$ for $b\in \mathbb{R}.$ 
\end{teo}

Next, we reduce the study of the bounded weighted composition operators on $B^2_{\sigma}$ to the study of the bounded composition operators, and then we use Theorem \ref{result} to obtain the characterization of those operators that are cyclic.

\begin{cor}[Cyclicity]\label{cyclic-operator}  Let $\psi, \phi$ be entire functions with $\psi \not\equiv 0$ and such that $W_{\psi, \phi}\in L(B^2_\sigma).$ Then $W_{\psi, \phi}$ is cyclic if and only if  $\psi$ is a constant function and $\phi(z)=z+b,$ where either $b\in \mathbb{C}\backslash \mathbb{R}$ or $0<|b|\leq \pi/\sigma$ for $b\in \mathbb{R}$.
\end{cor}

\begin{proof} By Theorem \ref{boundedness}, we must consider the following two cases.\\
\textbf{Case 1.} Suppose $W_{\psi,\phi}$ of type I; that is, that $\phi\equiv b$ is constant and $\psi\in B^2_\sigma.$ Then for every $f\in B^2_{\sigma}$ and $n\in \mathbb{N},$ we have
\begin{align*}
(W_{\psi,\phi}^nf)(z)=\psi(b)^{n-1}f(b)\psi(z)
\end{align*}
which implies that the span of $\mathrm{orb}(W_{\psi,\phi})$ is generated by $\{f,\psi\}.$ Hence, $W_{\psi, \phi}$ is not cyclic.\\
\textbf{Case 2.} Suppose $W_{\psi, \phi}$ of type II; that is, $\phi(z)=az+b$ where $a\in \mathbb{R}$ with $0<|a|\leq1,$ $b\in \mathbb{R}$ and $\psi\in B^{\infty}_{(1-|a|)\sigma}.$ By Theorem \ref{cyclic}, it is enough to consider $a=\pm 1.$ In these cases,  $\psi$ is a constant function. Then, in both cases,  $W_{\psi,\phi}$ is a scalar multiple of $C_{\phi}.$ 
Therefore, the result follows from Theorem \ref{result}.
\end{proof}

\begin{cor}[Supercyclicity] Let $\psi, \phi$ be entire functions with $\psi \not\equiv 0$ and such that $W_{\psi, \phi}\in L(B^2_\sigma).$ Then $W_{\psi, \phi}$ is not supercyclic.
\end{cor}
\begin{proof} By Corollary \ref{cyclic-operator}, it is enough to consider $a=1.$ In this case, $\psi$ is constant and hence $W_{\psi, \phi}$ is a scalar multiple of $C_{\phi}.$ Since $C_{\phi}$ is normal (see \cite[Proposition 3]{Hai}) and normal operators are never supercyclic \cite[page 564]{Hilden-Wallen}, it follows that no scalar multiple of $C_{\phi}$ is supercyclic.
\end{proof}

\section{Complex symmetry of \texorpdfstring{$W_{\psi,\phi}$}{}}\label{s5}

We conclude this article by showing how results concerning cyclicity can lead to results concerning complex symmetry, and vice versa. If we assume that $T\in L(H)$ is both complex symmetric (with respect to the conjugation $J$) and cyclic, then the relation $T^*=JTJ$ implies that $T^*$ must also be cyclic. The conjugation $J$ acts as a bijection between the cyclic vectors of $T$ and $T^*.$ With this observation in mind, Theorem \ref{cyclic} helps us to reduce the problem of deciding when a weighted composition operator on $B^2_{\sigma}$ is complex symmetric to the problem of deciding when a composition operator on $B_\sigma^2$ is complex symmetric. 

Before proceeding, we establish an auxiliary result regarding some properties of operators of rank one, which will allow us to characterize the bounded weighted composition operators on $B^2_\sigma$ of type I that are complex symmetric, normal, self-adjoint and unitary.

\begin{lem}\label{rank-one-operator}
If $T\in L(H)$ has rank one, then the following statements hold.
\begin{enumerate}[label=\textnormal{(\arabic*)}]
\item There are $u,v\in H$ such that $Tx=\langle x, u\rangle v$ for all $x\in H.$
\item $T$ is complex symmetric.
\item \label{normaT} $T$  is normal if and only if $u=\gamma v$ for some $\gamma\in \mathbb{C}.$
\item \label{selfT} $T$ is self-adjoint if and only if $u=\gamma v$ for some $\gamma\in \mathbb{R}.$
\item If $\dim H>1,$ then $T$ is never unitary.
\end{enumerate}
\end{lem}
\begin{proof}
It is well known that every bounded operator of rank one admits such a representation and, by \cite[Corollary 5]{Garcia-Wogen}, they are always complex symmetric. Since $\dim H>1,$ it follows that $T$ is not surjective and hence $T$ is not invertible. Having made these observations, it is sufficient to prove (3) and (4). In order, notice that $T^*x=\langle x,v\rangle u$ for all $x\in H,$ and hence a simple computation gives
\begin{align}\label{normal-iff}
TT^*x=\langle x, v\rangle \|u\|^2v \qquad \text{and} \qquad T^*Tx=\langle x, u\rangle\|v\|^2u.
\end{align}
Assume $T$ is normal. Then \eqref{normal-iff} gives $\langle x, v\rangle \|u\|^2v=\langle x, u\rangle\|v\|^2u.$ In particular, we obtain 
\begin{align*}
u=\frac{\langle u,v\rangle}{\|v\|^2}v.
\end{align*}
Conversely, if $u=\gamma v$ for some $\gamma\in\mathbb{C},$ then 
\begin{align*}
T^*Tx=\langle x, u\rangle\|v\|^2u=|\gamma|^2\langle x, v\rangle\|v\|^2v=\langle x, v\rangle\|\gamma v\|^2v=TT^*x,
\end{align*}
which shows us that $T$ is normal. This proves (3). 	Finally, assume \(T\) is self-adjoint. Then $\langle x, u\rangle v=\langle x,v\rangle u$ for every $x\in H.$ Moreover, since self-adjoint operators are normal operators, it follows from  (3) that there is $\gamma\in \mathbb{C}$ such that $u=\gamma v.$ Hence
\begin{align*}
\overline{\gamma}\langle v,v\rangle v=\langle v, u\rangle v=\langle v, v\rangle u =\gamma \langle v, v\rangle v,
\end{align*}
which implies $\gamma\in \mathbb{R}.$ Conversely, if $u=\gamma v$ for some $\gamma\in \mathbb{R},$ then for every $x\in H,$ we get
\begin{align*}
T^*x=\langle x, v\rangle u=\langle x, \gamma u\rangle v=\langle x, u\rangle v=Tx 
\end{align*}
which shows us that $T$ is self-adjoint. This gives (4).
\end{proof}

For $a=\pm 1,$ let us consider the conjugation $J_a$ defined on $B^2_{\sigma}$ by $(J_af)(z)=\overline{f(-a\overline{z})}.$ In  \cite[Proposition 3]{Hai}, Hai, Noor and Severiano show that $C_{\phi}$ is complex symmetric on $B^2_{\sigma}$ if and only if $\phi(z)=az+b$ where $b\in \mathbb{C}.$ In this case, $C_{\phi}^*=J_aC_{\phi}J_a.$

\begin{thm}[Complex symmetry]\label{complex symmetry} Let $\psi, \phi$ be entire functions with $\psi\not\equiv 0$ and such that $W_{\psi, \phi}\in L(B^2_\sigma).$ Then $W_{\psi,\phi}$ on $B^2_{\sigma}$ is
\begin{enumerate}[label=\textnormal{(\arabic*)}]
\item \label{cs} complex symmetric if and only if one of the following conditions holds 
\begin{enumerate}[label=(\arabic*), font=\normalfont]
 \item[(1a)] $W_{\psi, \phi}$ is of type I. 
\item[(1b)] $W_{\psi, \phi}$ is of type II with $\phi(z)=az+b$ where $a=\pm 1,$ $b\in \mathbb{C}$ and $\psi$ is a constant function.
\end{enumerate}
\item \label{normal} normal if and only if one of the following conditions holds
\begin{enumerate}[label=(\arabic*), font=\normalfont]
\item[(2a)] $W_{\psi, \phi}$ is of type I with $\phi\equiv b$ and $\psi=\gamma k_b$ for some $\gamma\in \mathbb{C}.$
\item[(2b)] $W_{\psi, \phi}$ is of type II with $\phi(z)=az+b$ where either $a=1$ and $b\in \mathbb{C},$ or $a=-1$ and $b\in \mathbb{R},$ and in both cases $\psi$ is a constant function.
\end{enumerate}
\item \label{self-adjoint} self-adjoint if and only if one of the following conditions holds
\begin{enumerate}[label=(\arabic*), font=\normalfont]
\item[(3a)] $W_{\psi, \phi}$ is of type I with $\phi\equiv b$ and $\psi=\gamma k_b$ for some $\gamma\in \mathbb{R}.$

\item[(3b)] $W_{\psi, \phi}$ is of type II with $\phi(z)=az+b$ where either $a=1$ and $b\in i\mathbb{R},$ or $a=-1$ and $b\in \mathbb{R},$ in both cases $\psi\equiv c$ for some real number.
\end{enumerate}
\item \label{unitary} unitary if and only if $W_{\psi,\phi}$ is of type II with $\phi(z)=az+b$ where  $a=\pm1$ and $b\in \mathbb{R},$ and in both cases $\psi\equiv c$ for some complex number with $|c|=1.$
\end{enumerate}
\end{thm}

\begin{proof} By Theorem \ref{boundedness}, we must consider the following two cases.\\
\textbf{Case 1.} Suppose $W_{\psi,\phi}$ of type I; that is, that $\phi\equiv b$ is constant and $\psi\in B^2_\sigma.$ Then $W_{\psi,\phi}$ is a rank-one operator with $W_{\psi, \phi}f=\langle f,k_b\rangle \psi$. Therefore, in this case, the items (1a), (2a), (3a) and (4) follow from Lemma \ref{rank-one-operator}.\\
\textbf{Case 2.} Suppose $W_{\psi, \phi}$ of type II; that is, $\phi(z)=az+b$ where $a\in \mathbb{R}$ with $0<|a|\leq1,$ $b\in \mathbb{R},$ and $\psi\in B^{\infty}_{(1-|a|)\sigma}.$ By Theorem \ref{cyclic}, it is enough to consider $a=\pm 1$ (since $0<|a|<1$ implies that $W_{\psi,\phi}^*$ is cyclic while $W_{\psi, \phi}$ is not cyclic). In these cases,  $\psi$ is constant. For $\psi \equiv c,$ we obtain $W_{\psi, \phi}=cC_{\phi}.$ Then for every $f\in B^2_{\sigma},$ we get
\begin{align*}
(J_aW_{\psi, \phi}J_af)(z)&=(J_acC_{\phi}J_af)(z)=\overline{c}(J_aC_{\phi}J_af)(z)=\overline{c}(C_{\phi}^*f)(z)\\
&=(cC_{\phi})^*f(z)=(W_{\psi,\phi}^*f)(z),
\end{align*}
which shows that $W_{\psi,\phi}$ is complex symmetric. This proves (1b). Since normal operators are complex symmetric operators, we need only consider $a=\pm1$ and $\psi\equiv c$ for the remainder of the proof. $W_{\psi, \phi}$ is normal if and only if $C_{\phi}$ is normal or, equivalently, by \cite[Proposition 3]{Hai}, $a=1$ and $b\in\mathbb{C}$ or $a=-1$ and $b\in \mathbb{R}.$ This gives (2b).  $W_{\psi, \phi}$ is self-adjoint if and only if $cC_{\phi}=\overline{c}C_{\phi}^*$ or equivalently $c\in \mathbb{R}$ and $C_{\phi}$ is self-adjoint. By \cite[Proposition 3]{Hai}, this is also equivalent to $c\in \mathbb{R}$, $a=1$ and $b\in i\mathbb{R}$ or $a=-1$ and $b\in \mathbb{R}.$ This gives (3b). $W_{\psi, \phi}$ is unitary if and only if $C_{\phi}^{-1}=c\overline{c}C_{\phi}^*$ or equivalently $|c|=1$ and $C_{\phi}$ is unitary. By \cite[Proposition 3]{Hai}, this is also equivalent to $|c|=1$, $a=\pm1$ and $b\in \mathbb{R}.$ This gives (4).
\end{proof}

\section{Hilbert-Schmidtness of \texorpdfstring{$W_{\psi,\phi}$}{}}\label{s3}

By \cite[Proposition 3.1, Theorem 3.6]{Hay-Huy-Tien}, we have the following characterization of compact weighted composition operators on $B^2_\sigma.$

\begin{teo}[Compactness]\label{compactness} \normalfont Let $\psi, \phi$ be entire functions with $\psi \not\equiv 0$. Then $W_{\psi,\phi}$ is compact if and only if one of the following conditions holds
\begin{enumerate}[label=\textnormal{(\arabic*)}]

\item $\phi$ is constant and $\psi\in B^2_{\sigma}.$

\item $\phi(z)=az+b,a\in \mathbb{R},0<|a|<1, b\in \mathbb{C}$ and $\psi \in B^{\infty}_{(1-|a|)\sigma}$ with $\lim_{|z|\to\infty}\psi_{|\mathbb{R}}\left(z\right)=0.$
\end{enumerate}
\end{teo}

Our first goal in this section is to provide an additional condition equivalent to the compactness of $W_{\psi,\phi}.$ For this, let us introduce the truncation operator. For $T\in L(B^2_\sigma)$ and $r>0,$ we define the truncation operator $T_r:B^2_\sigma\to L^2(\mathbb{R})$ by
\begin{align*}
(T_rf)(t)=\chi_{(-r,r)}(t)(Tf)(t), \quad f\in B^2_\sigma.
\end{align*}

\begin{lem}\label{HS} Each $T_r$ is Hilbert–Schmidt.
\end{lem}
\begin{proof} By Tonelli's theorem and Parseval's identity, we obtain 
\begin{align*}
\|T_r\|_{HS}^2&=\sum_{n=-\infty}^{\infty}\|T_r\textbf{K}_n\|^2_{L^2(\mathbb{R})}=\sum_{n=-\infty}^{\infty}\left(\int^{\infty}_{-\infty}|(T_r\textbf{K}_n)(t)|^2dt\right)\\
&=\sum_{n=-\infty}^{\infty}\left(\int^{r}_{-r}|(T\textbf{K}_n)(t)|^2dt\right)=\sum_{n=-\infty}^{\infty}\left(\int^{r}_{-r}|\langle T\textbf{K}_n, k_t\rangle|^2dt\right)\\
&=\int^{r}_{-r}\left(\sum_{n=-\infty}^{\infty}|\langle T\textbf{K}_n, k_t\rangle|^2\right)dt=\int^{r}_{-r}\left(\sum_{n=-\infty}^{\infty}|\langle \textbf{K}_n, T^*k_t\rangle|^2\right)dt\\
&= \int^{r}_{-r}\|T^*k_t\|_\sigma^2dt\leq \|T^*\|^2\int_{-r}^r\|k_t\|_\sigma^2dt=\frac{2r\sigma\|T\|^2}{\pi}.
\end{align*}
This completes the proof.
\end{proof}

Since the closure of the Hilbert–Schmidt operators in the operator norm is the class of compact operators, we can use Lemma \ref{HS} to show that certain operators are compact.

\begin{prop}\label{compact-HS} Let $T\in L(B^2_\sigma).$ If $T_r\to i\circ T,$ as $r\to \infty,$ then $T$ is compact.
\end{prop}
\begin{proof} Since each $T_r$ is a Hilbert-Schmidt operator, convergence in operator norm implies that
 $i \circ T$ is compact. To conclude the proof, we must show that every bounded sequence in $B^2_\sigma$ admits
a subsequence whose image under $T $ converges. Let $(f_n)_{n=1}^{\infty}$ be a bounded sequence in $B^2_\sigma.$  By the compactness of $i\circ T,$ there exists a subsequence $(f_{n_k})_{k=1}^{\infty}$ such that $(i(Tf_{n_k}))_{k=1}^{\infty}$ is convergent. Since $i$ is an isometry, $(Tf_{n_k})_{k=1}^{\infty}$ is a Cauchy sequence and hence converges.
\end{proof}

With this in hand, we provide an additional characterization of the weighted composition operators on $B^2_\sigma$.

\begin{prop} Let $\psi, \phi$ be entire functions with $\psi\not\equiv 0$ and such that $W_{\psi, \phi}\in L(B^2_\sigma).$ Then the following statements are equivalent

\begin{enumerate}[label=\textnormal{(\arabic*)}]
\item $W_{\psi,\phi}$ is compact.

\item One of the following conditions holds:
\begin{enumerate}[label=(\arabic*), font=\normalfont]
\item[(2a)] $W_{\phi,\phi}$ is of type I.

\item[(2b)] $W_{\psi, \phi}$ if of type II where $ \phi(z)=az+b,a\in \mathbb{R},0<|a|<1, b\in \mathbb{C}$ and $\psi \in B^{\infty}_{(1-|a|)\sigma}$ with $\lim_{|z|\to\infty}\psi_{|\mathbb{R}}\left(z\right)=0.$
\end{enumerate}
\item $T_r\to i\circ W_{\psi,\phi},$ as $r\to\infty,$  where $T_r$ is the truncation operator of $W_{\psi,\phi}.$
\end{enumerate}
\end{prop}
\begin{proof} (1) $\iff$ (2) follows from Theorem \ref{compactness}. (3) $\implies (1)$ follows from Proposition \ref{compact-HS}. Then, it is enough to show that (2) $\implies$ (3).\\
\textbf{Case 1.} Suppose $W_{\psi,\phi}$ of type I; that is, that $\phi\equiv b$ is constant and $\psi\in B^2_\sigma$ (in particular, $\psi_{|\mathbb{R}}\in L^2(\mathbb{R})$). Then, for every $f\in B^2_\sigma,$ we have 
\begin{align*}
\|T_rf-i\circ W_{\psi, \phi}f\|_{L^2(\mathbb{R})}=\int_{|t|>r}|(W_{\psi, \phi}f)(t)|^2dt=|f(b)|^2\int_{|t|>r}|\psi(t)|^2dt\to 0,
\end{align*}
as $r\to \infty.$ Therefore, $T_r\to i\circ W_{\psi, \phi}.$\\
\textbf{Case 2.} Suppose $W_{\psi, \phi}$ of type II; that is, 
$\phi(z)=az+b$ where $a\in \mathbb{R}$ with $0<|a|<1$ and $b\in \mathbb{C},$ and $\psi \in B^{\infty}_{(1-|a|)\sigma}$ with $\lim_{|z|\to\infty}\psi_{|\mathbb{R}}\left(z\right)=0.$ Then
\begin{align*}
\|T_rf-i\circ W_{\psi, \phi}f\|_{L^2(\mathbb{R})}^2&=\int_{|t|>r}|\psi(t)|^2|f(at+b)|^2dt\leq \sup_{|t|>r}|\psi(t)|^2\int_{-\infty}^{\infty}|f(at+b)|^2dt\\
&\leq \sup_{|t|>r}|\psi(t)|^2\frac{e^{2\sigma|\mathrm{Im}(b)|}}{|a|}\|f\|_{\sigma}^2\to 0,
\end{align*}
as $r\to \infty.$ Therefore, $T_r\to i\circ W_{\psi, \phi}.$
\end{proof}

We finish this section by completely characterizing the bounded weighted composition operators on $B^2_\sigma$ that are Hilbert-Schmidt. First, recall every rank-one operator is Hilbert-Schmidt
and its Hilbert-Schmidt norm coincides with its operator norm \cite[Chapter VIII, Theorem 2.3]{Gohberg-Goldberg-Kaashoek}, therefore $W_{\psi,\phi}$ of type I is Hilbert-Schmidt.

\begin{thm}[Hilbert-Schmidtness] \label{Hilbert-Schmidtness} Let $\psi, \phi$ be entire functions with $\psi\not\equiv0$ and such that $W_{\psi, \phi}\in L(B^2_\sigma).$ Then $W_{\psi, \phi}$ is Hilbert-Schmidt if and only if one of the following conditions holds
\begin{enumerate}[label=\textnormal{(\arabic*)}]
\item $W_{\psi, \phi}$ is of type I.

\item $W_{\psi, \phi}$ is of type II with $\phi(z)=az+b,$ $a\in \mathbb{R},$ $0<|a|<1,$ $b\in \mathbb{C}$ and $\psi\in L^2(\mathbb{R}).$
\end{enumerate}
In both cases, we have $\|W_{\psi, \phi}\|_{HS}=\|k_b\|_{\sigma}\|\psi_{|\mathbb{R}}\|_{L^2(\mathbb{R})}$ $\mathrm{(}$where in the case $\mathrm{(}1\mathrm{)}$, $\phi\equiv b\mathrm{)}$.
\end{thm}

\begin{proof}By Theorem \ref{boundedness}, it is enough to consider $W_{\psi,\phi}$ of type II; that is,$\phi(z)=az+b,$ $a\in \mathbb{R}$ with $0<|a|\leq 1, b\in \mathbb{C}$ and $\psi\in B^{\infty}_{(1-|a|)\sigma}$. In this case, we have $\mathrm{Im}(at+b)=\mathrm{Im}(b)$ for every $t\in \mathbb{R},$ which gives  $\|k_{at+b}\|_\sigma=\|k_b\|_\sigma.$  Then, using Tonelli's theorem and Parseval's identity as in the proof of Lemma \ref{HS}, we obtain
\begin{align}\label{hs}
\|W_{\psi, \phi}\|_{HS}^2
=\int^{\infty}_{-\infty}|\psi(t)|^2\|k_{at+b}\|_{\sigma}^2dt=\|k_b\|_{\sigma}^2\|\psi_{|\mathbb{R}}\|_{L^2(\mathbb{R})}^2.
\end{align}
If $\psi\in L^2(\mathbb{R})$ and $0<|a|<1,$ then \eqref{hs} is finite and hence $W_{\psi, \phi}$ is a non-zero Hilbert-Schmidt operator. Conversely, if $W_{\psi, \phi}$ is Hilbert-Schmidt then \eqref{hs} implies that $\psi \in L^2(\mathbb{R}).$
  It remains to show that $|a|<1.$ If $|a|=1,$ then  $\psi$ is a constant function. Since the only constant function in $L^2(\mathbb{R})$ is the identically zero function, it follows that $\psi\equiv0.$ However, this contradicts our assumption. Therefore $0<|a|<1.$ 
\end{proof}

\begin{exa}\label{exa2} Let $\phi(z)=az+b$ where $a\in \mathbb{R}$ with $0<|a|<1,$ $b\in \mathbb{C}$ and $\psi_2(z)=\frac{\sin(1-|a|)\sigma z}{(1-|a|)\sigma z}.$ Since $\psi_2\in B_{(1-|a|)\sigma}^{\infty}$ and 
\begin{align*}
\int^{\infty}_{-\infty}|\psi_2(t)|^2dt=\int^{\infty}_{-\infty}\frac{\sin^2(1-|a|)\sigma t}{[(1-|a|)\sigma t]^2}dt=\frac{1}{(1-|a|)\sigma}\int^{\infty}_{-\infty}\frac{\sin^2 x}{x^2}dx=\frac{\pi}{(1-|a|)\sigma},
\end{align*}
it follows from Theorem \ref{Hilbert-Schmidtness} that $W_{\psi_2, \phi}$ is Hilbert-Schmidt.
\end{exa}

\section{Declaration of generative AI and AI-assisted technologies in the writing process}

During the preparation of this work, we used GPT-6 and GPT-6.2 to obtain Examples
\ref{exa1} and \ref{exa2}. Furthermore, we consulted ChatGPT to investigate the zeros of the weight functions. It provided the statement of Lemma \ref{zeros}, for which we developed a proof.

We also used AI tools to improve the wording and formatting of the manuscript and
to assist in reviewing the mathematical arguments. We take full responsibility for all
mathematical claims, citations and the final text.

\section{Acknowledgments}
We thank João V. A. Pinto, who, during his participation in the XIX ENAMA (held in Juiz de Fora, Brazil), raised questions about extending the results of \cite{Hai} on the cyclic behavior of composition operators on Paley–Wiener spaces to weighted composition operators.
\printbibliography


\end{document}